\pdfoutput=1
\documentclass[11pt,a4paper]{article}
\usepackage[T1]{fontenc}
\usepackage{lmodern,microtype}
\usepackage[margin=25mm]{geometry}
\usepackage{amsmath,amssymb,amsthm,mathtools,booktabs,array}
\usepackage{graphicx,float}
\usepackage{xcolor,caption}
\definecolor{navy}{HTML}{403D80}
\definecolor{teal}{HTML}{237A48}
\definecolor{rust}{HTML}{BC392E}
\definecolor{gold}{HTML}{C28A19}
\definecolor{pale}{HTML}{EEF5EC}
\definecolor{slate}{HTML}{59616E}
\usepackage[authoryear,round]{natbib}
\usepackage[colorlinks=true,linkcolor=red,citecolor=blue,urlcolor=blue]{hyperref}
\newtheoremstyle{colored}{8pt}{8pt}{\itshape}{}{\bfseries\color{red!65!black}}{.}{.5em}{}
\theoremstyle{colored}\newtheorem{theorem}{Theorem}[section]\newtheorem{lemma}[theorem]{Lemma}\newtheorem{proposition}[theorem]{Proposition}\newtheorem{corollary}[theorem]{Corollary}
\theoremstyle{definition}\newtheorem{definition}[theorem]{Definition}\newtheorem{example}[theorem]{Example}
\newcommand{\R}{\mathbb R}
\newcommand{\M}{\mathcal M}
\newcommand{\D}{\Delta}
\newcommand{\grad}{\operatorname{grad}}
\newcommand{\Hess}{\operatorname{Hess}}
\newcommand{\tr}{\operatorname{tr}}
\newcommand{\diag}{\operatorname{diag}}

\newcommand{\dd}{\mathrm d}
\newcommand{\norm}[1]{\lVert#1\rVert}
\newcommand{\ip}[2]{\langle #1,#2\rangle}
\newcommand{\doi}[1]{\href{https://doi.org/#1}{\nolinkurl{doi:#1}}}
\newcommand{\arx}[1]{\href{https://arxiv.org/abs/#1}{arXiv:#1}}
\newcommand{\one}{\mathbf{1}}
\title{Stability of Pareto Sets on Hadamard Manifolds\\[4pt]
}
\author{Mustapha Kaci\\[7pt]
{\normalsize Laboratory of Mathematics and Statistics and Their Applications,}\\[3pt]
{\normalsize University of Science and Technology of Oran Mohamed Boudiaf (USTO-MB),}\\[3pt]
{\normalsize El Mnaouar, P.O. Box 1505, Bir El Djir, Oran 31000, Algeria.}\\[3pt]
{\normalsize Djillali Liabes University, P.O. Box 89, Sidi Bel Abbes 22000, Algeria.}\\[5pt]
{\small\href{mailto:kaci.mustapha.95@gmail.com}{\texttt{kaci.mustapha.95@gmail.com}}\quad and\quad
\href{mailto:mustapha.kaci@univ-sba.dz}{\texttt{mustapha.kaci@univ-sba.dz}}}}
\date{}
\begin{document}
\maketitle
\begin{abstract}
A small change in the objectives can move every efficient decision by a small distance while destroying the possibility of recovering its weights. We study these two effects for smooth, uniformly strongly geodesically convex objectives on a finite-dimensional Hadamard manifold. The least singular value of the gradient map on the space of weight differences controls both inverse sensitivity and the persistence of a regular parametrization. We give a sufficient perturbation bound, a finite sampling estimate for this singular value, and a formula for the second fundamental form of the front. For squared distances to positive definite matrices, independent changes of scale lead to an exact distance-to-rank-loss problem on the determinant-one manifold. With three matrices this problem has a closed-form solution. For three freely moving centres the critical radius equals the smallest radius of a geodesic tube containing them. It is half the smallest altitude for triangles in a flat. In the hyperbolic plane four sign choices suffice to compute it from the three side lengths.
\end{abstract}
\noindent\textbf{Keywords.} Multiobjective optimization, Hadamard manifold, Pareto front, sensitivity analysis, matrix geometric mean.\\
\textbf{2020 Mathematics Subject Classification.} 90C29, 90C31, 53C22, 15B48.

\section{Introduction}
Suppose that three covariance matrices represent three competing estimates of the same quantity. A decision maker selects a compromise by minimizing a weighted sum of squared distances to these matrices. After a change in calibration, each estimate is multiplied by a positive scalar. How far does the compromise move? Can its weights still be inferred from the observed matrix? The first question concerns displacement. The second concerns whether an entire family of distinct preferences can produce the same observation.

A simple Euclidean example separates the two questions. Let the objectives be half the squared distances to $(-1,0),(0,\delta),(1,0)$, with $\delta>0$. Every weighted minimizer is the corresponding convex combination. Moving the second centre to the origin moves each minimizer by at most $\delta$. Yet the middle vertex and the midpoint of the opposite edge now give the same decision. This collapse can occur for arbitrarily small $\delta$ across this family of problems. A stability estimate for recovering the weights must therefore include a measure of the initial geometry.

\subsection{Related work}

In Euclidean space, \citet{hamada} proved that a strongly convex $C^r$ problem admits a surjective parametrization by the weight simplex. Under a corank-one hypothesis, the parametrization identifies the faces with the Pareto sets of the corresponding subproblems. Their results also address generic perturbations in suitable dimensions. \citet{ichiki} treated $C^1$ objectives and developed a transversality result for linear perturbations. Genericity and a perturbation bound for a given data set answer different questions. Here the data are fixed and the perturbation size is measured before the perturbed efficient set is known.
\\
\citet{bianchi} developed local and global condition numbers for convex multiobjective problems on a Euclidean ball and studied distance to ill-posedness under restricted perturbations. Their distinction between a single solution and the whole solution set is particularly relevant here. We choose a specific failure event, namely loss of differential rank somewhere on the closed weight simplex. Another use of the weight parametrization is the optimization of a preference function over the Pareto set, as in \citet{roy}. For this purpose a decision may correspond to several admissible weights. In contrast, inference from an observed compromise requires knowing whether these weights can be distinguished. The dimension and position of the weight fibre then matter.
\\

The geometric extension of convex optimization to manifolds is developed in several monographs \citep{ref59,ref1,boumal}. The relationships between convexity, generalized monotonicity and tangent-space formulations have been studied specifically on Hadamard manifolds \citep{ref3,ref38}. Subdifferential and generalized-gradient tools for less regular objectives are available in the nonsmooth literature \citep{ref39,ref34,ref26}. In constant negative curvature, \citet{ref28} examine the geodesic convexity of quadratic functions. These works clarify the distinction between Euclidean convexity in coordinates and intrinsic convexity, which is essential for the uniform Hessian assumption used below.

A substantial literature concerns methods for finding efficient or critical decisions. Early proximal methods on Riemannian manifolds were proposed in foundational work \citep{ref29,ref47,ref44}; see also the correction concerning geodesic convexity by \citet{ref22}. For vector-valued objectives on Hadamard manifolds, proximal methods have been developed \citep{ref7,ref8,ref54}, with inexact and generalized variants for quasiconvex problems \citep{ref45,ref46}. Related developments using quasi-distances and Bregman regularization are also available \citep{ref49,ref67,upadhyay2026}. Descent methods for scalar objectives have been investigated \citep{ref48,ref27}. These algorithmic contributions address the computation and convergence of solutions. Our concern is instead the conditioning of the entire weight-to-solution map once the scalarized minimizers are well defined.
\\

On Hadamard manifolds, connections between vector optimization and variational inequalities have been established under strong geodesic convexity and nonsmooth assumptions \citep{jayswal,ref66,ref69}. Variational formulations for equilibria on Riemannian manifolds are considered by \citet{ref37}. A complementary literature studies efficiency conditions, constraint qualifications and duality for constrained problems, including fractional and interval-valued models \citep{ref31,ref60,ref64,wang2026}. Semi-infinite vector problems have also been treated extensively \citep{ref58,upadhyayRAIRO,ref62,ref61,ref63,ref65}. In the smooth unconstrained setting considered here, the stationarity condition takes the particularly simple form of a convex combination of gradients equal to zero. We focus on the uniqueness of that combination, its quantitative sensitivity, and loss of rank on the closed simplex. This requires information about the gradient map as a whole, beyond pointwise optimality criteria.
\\

The stationarity equations of a weighted problem also provide a way to trace its solutions. For smooth biobjective problems, \citet{bolten} used numerical integration to follow locally optimal solutions. In the present setting the scalarized Hessian is invertible for every weight, including weights on proper faces. The same linear solve gives both the differential of the decision map and the normal curvature of its image in objective space. For an algorithmic treatment of multicriteria descent on manifolds, see \citet{bento}. Our question concerns the geometry of all scalarized minimizers rather than the trajectory of a descent algorithm.
\\

The geometric background comes from the Riemannian centre of mass \citep{karcher} and convex analysis on Hadamard spaces \citep{bacak}. In the squared-distance case the efficient decisions are precisely weighted means. For conditions ensuring existence, uniqueness and convexity of Riemannian centres of mass, see also \citet{afsari}. The contraction theory of barycentres \citep{sturm} already controls their displacement under movement of the data. The inverse problem of recognizing a weighted mean is studied by \citet{goodwin}. For a smooth Hadamard manifold the recognition test involves the convex hull of tangent vectors. We retain all feasible weights in this test and examine the stability of their uniqueness.
\\

For squared distances, regularity of the barycentric map is also a question about Riemannian simplices. \citet{dyer} study nondegeneracy and triangulations, while \citet{deylen} estimate distortion and derivatives of barycentric coordinates. The logarithmic description of affine dependence is central in the barycentric subspaces of \citet{pennec}. For positive definite matrices, the affine-invariant metric and the least-squares mean have been developed in particular by \citet{bhatia} and \citet{lawson}. Further matrix-geometric background is supplied by \citet{ref50}, and extensions of the matrix mean equations to vector fields by \citet{ref40}. The hyperbolic geometry of Karcher means of determinant-one triples is studied directly by \citet{ghiglioni}. Convex-hull and extent constructions in the positive definite cone based on horoballs are developed in \citet{ref30}. In hyperbolic geometry, the width and thickness of convex bodies have been investigated by \citet{lassak,lassak2024}; the radius studied here is defined instead by containment in a tube about a geodesic. We use the separation of log-determinant and determinant-one coordinates to isolate exactly which changes of scale can destroy rank.

\subsection{Questions and principal results}
For a family of objectives $F$ let $\Phi_F(w)$ denote the unique minimizer of the weighted sum and write $P_F$ for its efficient set. We ask separately whether $\Phi_F$ covers $P_F$, whether two weights can represent the same decision, and whether the inverse map is Lipschitz. These questions agree neither at a singular boundary point nor under arbitrary changes in the data.

\paragraph{Regularity.}
Theorem~\ref{simp} gives the Hadamard counterpart of the weighted parametrization in \citet[Theorem 1.1]{hamada}. The characterization concerns the canonical weight map. We do not assert that every possible smooth parametrization must arise from weighted sums. An example in Section~\ref{singular} has unique weights everywhere and a singular derivative at one vertex. Its inverse has optimal H\"older exponent $1/2$.

\paragraph{Sensitivity.}
Write $E=\{h:\sum_i h_i=0\}$. The quantity that governs regular recovery is
\[
 \sigma(F)=\min_{x\in P_F}\ \min_{\substack{h\in E\\\norm h_2=1}}
 \left\|\sum_{i=1}^m h_i\grad f_i(x)\right\|_x .
\]
This definition uses all tangent directions, even at a vertex. Theorems~\ref{inverse} and~\ref{equiv} characterize positive margin by a global metric property. Theorem~\ref{stable} estimates the change in the margin without assuming that the perturbed efficient set is known. Proposition~\ref{net} gives a finite sampling bound.

\paragraph{Two models for moving centres.}
For half squared distances to positive definite matrices $A_i$, the first model allows only $A_i\mapsto e^{t_i}A_i$. Theorem~\ref{exact} expresses the first loss of rank as a minimization over normalized means. Proposition~\ref{ambiguity} identifies the additional constraint for actual nonuniqueness. The second model allows arbitrary movement of three centres. Theorem~\ref{tube} relates its critical radius to geodesic approximation and gives an exact value for triangles in a flat. Proposition~\ref{lorentz} gives a finite formula in the hyperbolic plane. The two models lead to different answers even for the same three matrices.

\paragraph{Organization.}
Sections~\ref{pre} and~\ref{structure} develop the geometric and topological framework. Sections~\ref{diff} and~\ref{stab} treat differential conditioning and perturbations. Sections~\ref{matrix} and~\ref{unrestricted} study the two radii. Section~\ref{num} gives two reproducible examples.

\section{Geometric preliminaries}\label{pre}
\subsection{Geodesics, gradients and strong convexity}
For the standard Riemannian results used below, including the variation formulas, see \citet{lee}. Throughout, $(\M,g)$ is a finite-dimensional complete, simply connected Riemannian manifold of nonpositive sectional curvature. We denote its dimension by $n$. The Cartan--Hadamard theorem makes $\exp_x:T_x\M\to\M$ a global diffeomorphism. Its inverse is denoted by $\log_x$. The unique constant-speed minimizing geodesic from $x$ to $z$ on $[0,1]$ is
\[
 \gamma(t)=\exp_x(t\log_x z),\qquad d(x,z)=\norm{\log_x z}_x .
\]
Parallel transport $\Pi_{x\to z}$ along this geodesic preserves inner products. It allows comparison of gradients at different points. Compactness of closed bounded sets follows from Hopf--Rinow.

For a differentiable function $f$, $\dd f_x(v)=\ip{\grad f(x)}{v}_x$. We regard $\Hess f(x)v=\nabla_v\grad f$ as a self-adjoint operator, where $\nabla$ is the Levi-Civita connection. Along a geodesic the second derivative is $\ip{\Hess f\,\dot\gamma}{\dot\gamma}$. Thus $\Hess f\succeq\mu I$ for $\mu>0$ implies, by two integrations,
\begin{equation}\label{conv}
 f(z)\ge f(x)+\ip{\grad f(x)}{\log_x z}_x+\tfrac{\mu}{2}d(x,z)^2.
\end{equation}
We use the following consequences repeatedly.
\begin{lemma}\label{error}
If $f\in C^2(\M)$ and $\Hess f\succeq\mu I$, it has a unique minimizer $x_f$ and
\begin{equation}\label{resid}
 d(x_f,z)\le \mu^{-1}\norm{\grad f(z)}_z .
\end{equation}
If $\norm{\Hess f}\le L$ along the segment from $x$ to $z$, then
$\norm{\Pi_{z\to x}\grad f(z)-\grad f(x)}_x\le Ld(x,z)$.
\end{lemma}
\begin{proof}
With $x$ fixed, the right-hand side of \eqref{conv} is bounded below by a quadratic in $d(x,z)$ with positive leading coefficient. Sublevels are compact and the minimum is attained. At a critical point \eqref{conv} gives uniqueness. Along the unit-speed segment from $x_f$ to $z\ne x_f$ the derivative starts at zero and increases at rate at least $\mu$. Its terminal value is bounded by the gradient norm. This proves \eqref{resid}. Integrating the covariant derivative of the gradient after transporting it back to $x$ gives the last assertion.
\end{proof}

An important example is $f_a(x)=d(x,a)^2/2$. First variation gives $\grad f_a(x)=-\log_x a$. For clarity, the Hessian bound $\Hess f_a\succeq I$ follows from second variation. Along the geodesic from $a$ to $x$ on $[0,1]$ let $J$ be the Jacobi field with $J(0)=0$, $J(1)=v$. The index form for the energy is
\[
 \ip{\Hess f_a(x)v}{v}
 =\int_0^1\big(\norm{\nabla_t J}^2-
 \ip{R(J,\dot\gamma)\dot\gamma}{J}\big)\,\dd t
 \ge\int_0^1\norm{\nabla_t J}^2\,\dd t\ge\norm v^2 .
\]
Here nonpositive curvature fixes the sign of the curvature term. The last step follows by parallel transport and Cauchy--Schwarz. At $a$ the Hessian is the identity in normal coordinates.

\subsection{The weight simplex}
We minimize $F=(f_1,\ldots,f_m):\M\to\R^m$ componentwise, with $m\ge2$. Unless stated otherwise, $f_i\in C^r$, $r\ge2$, and $\Hess f_i\succeq\mu I$ for the same $\mu>0$. A decision $x$ is efficient if there is no $z$ with $F(z)\le F(x)$ and $F(z)\ne F(x)$. Write $P$ for the efficient set and $Q=F(P)$ for the front. Set
\[
 \D=\{w\in\R^m_+:\one^\top w=1\},\qquad
 E=\{h\in\R^m:\one^\top h=0\}.
\]
For a nonempty index set $I$, the face $\D_I$ consists of weights vanishing outside $I$. We use smoothness on the closed simplex to mean local smooth extendibility to its affine hull. At a boundary point the tangent space is still $E$, whereas feasible one-sided directions form the cone
\[
 C_w=\{h\in E:h_i\ge0\ \text{whenever }w_i=0\}.
\]
An embedding here is an injective immersion that is a homeomorphism onto its image, with the induced manifold-with-corners structure.

\subsection{Faces, subproblems and regularity}
For $\varnothing\ne I\subseteq\{1,\ldots,m\}$, let $\pi_I$ retain the coordinates indexed by $I$, and let $P_I$ be the efficient set of $F_I=\pi_I\circ F$. The two sets $F(P_I)$ and $F_I(P_I)$ lie in different spaces when $I$ is proper. This distinction is useful when one compares front faces with lower-dimensional subproblems.

\begin{definition}[Face-compatible parametrization]\label{definition}
A continuous map $\phi:\D\to\M$ is face-compatible if $\phi(\D_I)=P_I$ for every nonempty $I$. It is regular of class $C^k$, $k\ge1$, if both $\phi|_{\D_I}$ and $F_I\circ\phi|_{\D_I}$ are $C^k$ embeddings for every $I$.
\end{definition}
This formulation uses the decision map to describe the simplicial structure of \citet[Definition 2.1]{hamada}. The coordinates on a face are obtained by setting the omitted weights to zero. The corresponding tangent space is $E_I=\{h\in E:h_j=0\text{ for }j\notin I\}$. Regularity requires $\dim\M\ge m-1$. In particular, dimension alone can rule out a regular parametrization.

\begin{lemma}[A test for the rank condition]\label{test}
Suppose $w\in\D$ and $g_i\in T_x\M$ satisfy $\sum_iw_i g_i=0$. For the map $G:h\mapsto\sum_i h_i g_i$, the following are equivalent:
\begin{enumerate}
\item $\operatorname{rank}G=m-1$.
\item The only element of $\ker G$ with coordinate sum zero is zero.
\item The $m-1$ vectors $g_1-g_m,\ldots,g_{m-1}-g_m$ are linearly independent.
\end{enumerate}
\end{lemma}
\begin{proof}
Every $u$ has the unique decomposition $u=(\one^\top u)w+h$ with $h\in E$. Thus $G(E)=G(\R^m)$. The vectors $e_i-e_m$, $1\le i<m$, form a basis of $E$ and have the displayed differences as their images.
\end{proof}
The differences test injectivity. To compute a singular value with Euclidean weight norms one must instead use an orthonormal basis of $E$ or account for the Gram matrix of the chosen basis.

\section{Weight recovery and the faces of the efficient set}\label{structure}
Define $f_w=\sum_i w_if_i$, $\Phi(w)=\arg\min f_w$ and $Y(w)=F(\Phi(w))$. For $x\in\M$ let
\[
 G_x u=\sum_i u_i\grad f_i(x),\quad B_x=G_x|_E,\quad
 H_w=\Hess f_w(\Phi(w)).
\]
The adjoint $G_x^*$ is $\dd F_x$. Euclidean norms apply to weights and objective vectors. Norms on tangent spaces use $g$, and operator norms are induced by these choices.

\begin{theorem}[Scalarization and regularity]\label{simp}
One has $P=\Phi(\D)$ and $\Phi^{-1}(x)=\D\cap\ker G_x$ for $x\in P$. Both $\Phi$ and $Y$ are $C^{r-1}$. For $x=\Phi(w)$ and $h\in E$,
\begin{equation}\label{jac}
 D\Phi_w h=-H_w^{-1}B_xh,\qquad DY_w h=-G_x^*H_w^{-1}B_xh .
\end{equation}
The following conditions are equivalent.
\begin{enumerate}
\item $\operatorname{rank}G_x=m-1$ for every $x\in P$.
\item $\Phi$ is a $C^{r-1}$ embedding.
\item $Y$ is a $C^{r-1}$ embedding.
\end{enumerate}
The image $\Phi(\D_I)$ is the efficient set for the objectives indexed by $I$. Its front is obtained by projecting $Y(\D_I)$ onto the same coordinates.
\end{theorem}
\begin{proof}
Lemma~\ref{error} gives a unique minimizer for every $w$. A decision dominating $\Phi(w)$ would have weighted value no larger than the minimum. Even if the improvement occurs only in zero-weight objectives, uniqueness excludes a distinct decision with that value.

Conversely, let $x$ be efficient and project zero onto the convex hull of the gradients at $x$. If the projection $p$ is nonzero, then $\ip{p}{\grad f_i(x)}\ge\norm p^2$ for all $i$. Moving a short distance along $-p$ strictly decreases every objective, a contradiction. Thus some $w\in\D$ satisfies $G_xw=0$. By \eqref{conv} this is equivalent to $x=\Phi(w)$.

Consider the section $(z,u)\mapsto G_z u$ with $u$ in the affine hull of $\D$. In a local frame its derivative in $z$ at $(x,w)$ is represented by $H_w$, since terms multiplying the vanishing section drop out. The implicit function theorem applies because $H_w\succeq\mu I$. For nearby weights in the simplex the local solution is the unique minimizer. Differentiating gives \eqref{jac}. In particular $P$ and $Q$ are compact.

Since $G_xw=0$ and $\R^m=E\oplus\R w$, the rank condition is equivalent to injectivity of $B_x$. It forces each weight fibre to be a singleton. Moreover $\ker D\Phi_w=\ker DY_w=\ker B_x$, where the middle equality follows from
\begin{equation}\label{gram}
 -\ip h{DY_wh}=\ip{B_xh}{H_w^{-1}B_xh}.
\end{equation}
If two efficient decisions have equal objective vectors, a weight minimizing at the first also minimizes at the second. Uniqueness makes the decisions equal. We have therefore proved injectivity and immersion of both maps under the rank condition. Compactness gives embeddings, and the kernel identities prove necessity. Applying the scalarization argument to the subfamily proves the face assertion. Under the rank condition its own parametrization is regular since its weight differences extend by zero into $E$.
\end{proof}

\subsection{The geometry of weight fibres}
\begin{corollary}[Face intersections and strata]\label{strata}
Under the rank condition, put $P_\varnothing=\varnothing$. Then
\[
 P_I\cap P_J=P_{I\cap J},\qquad
 P_I\setminus\bigcup_{\varnothing\ne J\subsetneq I} P_J
 =\Phi(\operatorname{relint}\D_I).
\]
The right-hand side is a smooth stratum of class $C^{r-1}$ and dimension $|I|-1$. At a point on this stratum the positive coordinates of the unique weight are exactly those indexed by $I$.
\end{corollary}
\begin{proof}
By injectivity, taking images commutes with intersection and set difference. Apply these facts to the faces of $\D$ and use Theorem~\ref{simp}. The relative interior is open in the affine hull of its face.
\end{proof}

Even when the rank condition fails, $F|_P$ is a homeomorphism onto $Q$. Indeed, the proof of Theorem~\ref{simp} establishes its injectivity independently of rank, and $P$ is compact. Thus a loss of information occurs in passing from weights to decisions. Passing from efficient decisions to their full objective vectors identifies no further points.

\begin{proposition}[Boundary weights]\label{boundary}
For $x=\Phi(w)$, the weight $w$ is unique if and only if $\ker G_x\cap C_w=\{0\}$.
\end{proposition}
\begin{proof}
A second weight gives a nonzero feasible kernel direction by subtraction. Conversely, if $h$ is such a direction, $w+th$ remains in the simplex for small $t>0$ and annihilates the gradient map.
\end{proof}
For half squared Euclidean distances to $(0,0),(1,0),(2,0)$, the first centre has a unique weight even though the rank is one. The middle centre admits every weight $(t,1-2t,t)$ with $0\le t\le1/2$. Thus the rank test characterizes regularity on the full tangent space, while the cone test answers the pointwise inverse question.

\subsection{A singular vertex with unique weights}\label{singular}
The examples of \citet[Section 3]{hamada} show how a rank defect can collapse a segment of weights. We now consider a different boundary behaviour. A face-compatible homeomorphism may be singular at one vertex without identifying any two weights.

\begin{proposition}\label{holder}
Fix $0<\lambda<1$. On $\R^2$ take
\[
 f_1(x,y)=\tfrac12(x^2+y^2),\qquad
 f_2=f_1-x,\qquad f_3=f_1-2x+\lambda xy.
\]
The weight map is a homeomorphism onto $P$. Its derivative has rank two except at $e_1$, where the rank is one. Its inverse is globally $1/2$-H\"older on $P$ and is not $\alpha$-H\"older on any neighbourhood of $\Phi(e_1)$ for $\alpha>1/2$.
\end{proposition}
\begin{proof}
The eigenvalues of the third Hessian are $1\pm\lambda$, so the common modulus is $1-\lambda$. Write $w=(1-u-v,u,v)$. The stationarity equations are $x+\lambda vy=u+2v$ and $y+\lambda vx=0$, giving
\begin{equation}\label{pinch}
 x=\frac{u+2v}{1-\lambda^2v^2},\qquad y=-\lambda vx .
\end{equation}
Only $e_1$ yields $x=0$. Elsewhere $v=-y/(\lambda x)$ and $u=x(1-\lambda^2v^2)-2v$. Compactness proves the homeomorphism assertion. The gradient differences relative to the first objective are $(-1,0)$ and $(-2+\lambda y,\lambda x)$. Their determinant is $-\lambda x$, so Lemma~\ref{test} and \eqref{jac} give the ranks.

Let $(x,y)$ and $(x',y')$ be image points with $x\ge x'$ and write $d_0$ for their Euclidean distance. Since $0\le v\le x/2$ and $0\le v'\le x'/2$, we have $|v-v'|\le x/2$. Also
\[
 x|v-v'|\le |y-y'|/\lambda+v'|x-x'|\le(1+\lambda^{-1})d_0 .
\]
Multiplying the first bound by $|v-v'|$ gives $|v-v'|^2\le(1+\lambda^{-1})d_0/2$. The formula for $u$ is Lipschitz in $(x,v)$ on the bounded rectangle containing the data. Since $P$ has finite diameter, the same H\"older bound, up to a constant, follows for $u$ and $1-u-v$.

Finally compare $(u,v)=(2t,0)$ and $(0,t)$ for $0<t<1/2$. Their weights are $\sqrt6\,t$ apart. Their images have difference in the first coordinate of magnitude $2\lambda^2t^3/(1-\lambda^2t^2)$ and in the second of magnitude $2\lambda t^2/(1-\lambda^2t^2)$. An exponent $\alpha>1/2$ would require $t=O(t^{2\alpha})$ as $t\downarrow0$, which is impossible.
\end{proof}
\begin{figure}[htbp]\centering
\includegraphics[width=.94\linewidth]{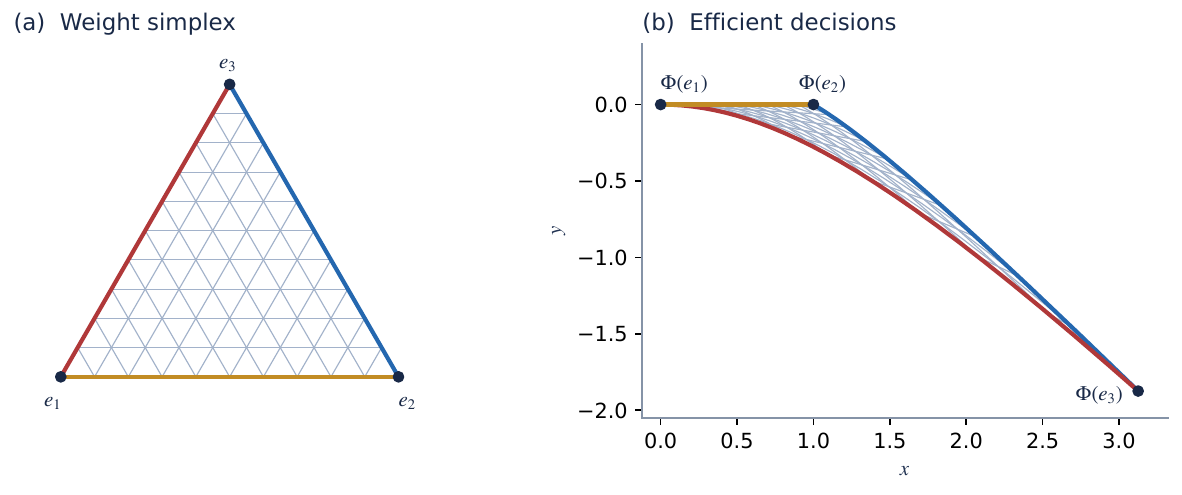}
\caption{The map \eqref{pinch} with $\lambda=0.6$. The three colours follow the three edges. The images of the two edges issuing from $e_1$ have the same tangent line at the origin. Interior curves are images of lines of constant weight. The right panel uses the same unit length on both axes.}\label{pinchfig}
\end{figure}
The H\"older assertion compares pairs of nearby decisions. If one point is fixed at the origin, $u+2v\le x$ gives a linear bound instead. It is the comparison of two approaching branches that detects the loss of Lipschitz continuity in Figure~\ref{pinchfig}.

\section{The geometry of inverse sensitivity}\label{diff}
For $x\in P$ set $b(x)=\min_{h\in E,\ \norm h=1}\norm{B_xh}$ and define
\begin{equation}\label{constants}
 \sigma=\min_{x\in P} b(x),\qquad K=\max_{x\in P}\norm{B_x},\qquad
 L_0=\max_{w\in\D}\norm{H_w}.
\end{equation}
These extrema exist by continuity in local orthonormal frames and compactness. The rank condition in Theorem~\ref{simp} is equivalent to $\sigma>0$.

\begin{proposition}[Two induced metrics]\label{curv}
Suppose $\sigma>0$. At $x=\Phi(w)$ the tangent space of $P$ is $H_w^{-1}B_x(E)$ and its orthogonal complement is $\ker(B_x^*H_w^{-1})$. The decision metric and the front metric in weight coordinates are
\[
 g_P(h,k)=\ip{B_x h}{H_w^{-2}B_x k},\qquad
 g_Q(h,k)=\ip{DY_wh}{DY_wk}.
\]
For $r\ge3$, choose the unit normal $N= w/\norm w$ on the front and the convention $\mathrm{II}_w(h,k)=\ip{N}{D^2Y_w[h,k]}$. Then
\begin{equation}\label{second}
 \mathrm{II}_w(h,k)=\frac{\ip{B_x h}{H_w^{-1}B_x k}}{\norm w}.
\end{equation}
In particular the second fundamental form is positive definite with this orientation.
\end{proposition}
\begin{proof}
The first assertions follow from \eqref{jac} and self-adjointness of $H_w$. The equality $\ip w{DY_wk}=0$ follows from $G_xw=0$. Differentiating in direction $h$ gives $\ip w{D^2Y_w[h,k]}=-\ip h{DY_wk}$. Substitution of \eqref{jac} proves \eqref{second}. Continuity from the relative interior gives the identity at boundary points.
\end{proof}

The normal determines the weight by $w=N/(\one^\top N)$. At the boundary this is the normal of the smooth supporting hypersurface given by the local parametrization. It need not be the only supporting direction of a set with boundary.

\begin{theorem}[Global inverse bounds]\label{inverse}
For $u,v\in\D$ the following estimates hold:
\begin{align}
 d(\Phi(u),\Phi(v))&\le (K/\mu)\norm{u-v},\label{forward}\\
 \ip{u-v}{Y(v)-Y(u)}&\ge (\sigma^2/L_0)\norm{u-v}^2.\label{inverseY}
\end{align}
If $L$ bounds every objective Hessian along every minimizing segment with endpoints in $P$, then
\begin{equation}\label{inverseX}
 d(\Phi(u),\Phi(v))\ge (\sigma/L)\norm{u-v}.
\end{equation}
Such an $L$ exists, for example on a closed ball containing $P$.
\end{theorem}
\begin{proof}
Integrating the speed in \eqref{jac} along $v+t(u-v)$ gives \eqref{forward}. With $h=u-v$, the integrand in the negative directional pairing \eqref{gram} is at least $\norm{B_xh}^2/L_0$. Integration proves \eqref{inverseY}. For \eqref{inverseX}, put $x=\Phi(u)$, $z=\Phi(v)$. Then
\[
 \sigma\norm{v-u}\le\norm{G_x(v-u)}
 =\norm{\grad f_v(x)-\Pi_{z\to x}\grad f_v(z)}
 \le Ld(x,z)
\]
by Lemma~\ref{error}. Closed balls are geodesically convex on a Hadamard manifold, so compactness and continuity supply the stated bound.
\end{proof}
In particular, observing two objective vectors at distance at most $\eta$ bounds the distance between their weights by $L_0\eta/\sigma^2$ when $\sigma>0$. Integrating a lower bound on the speed of a parametrized curve alone would only bound its length from below. The gradient comparison in \eqref{inverseX} instead bounds the distance between the endpoints.

\begin{theorem}[Metric characterization of regular recovery]\label{equiv}
The following conditions are equivalent:
\begin{enumerate}
\item $\sigma>0$.
\item There exists $c>0$ such that $d(\Phi(u),\Phi(v))\ge c\norm{u-v}$ on $\D$.
\item There exists $c'>0$ such that $\norm{Y(u)-Y(v)}\ge c'\norm{u-v}$ on $\D$.
\end{enumerate}
In either metric the canonical weight map is then bi-Lipschitz onto its image.
\end{theorem}
\begin{proof}
Theorem~\ref{inverse} and Cauchy--Schwarz give the two lower bounds with $c=\sigma/L$ and $c'=\sigma^2/L_0$. The upper bounds follow from \eqref{forward} and boundedness of $DY$ on $\D$. Conversely, take any interior weight $w$ and $h\in E$. Apply the asserted lower bound to $w$ and $w+th$, divide by $|t|$ and let $t\to0$. For the decision map the limit is $\norm{D\Phi_wh}$, as follows by taking normal coordinates at $\Phi(w)$. For the front the limit is $\norm{DY_wh}$. The resulting uniform differential bound extends by continuity to the closed simplex. Theorem~\ref{simp} and compactness now imply $\sigma>0$.
\end{proof}
The use of interior weights before taking the boundary limit is essential. At a vertex some tangent directions cannot be tested by a segment starting from that vertex.

\paragraph{An alternative description via the optimal value.}
Set $V(w)=f_w(\Phi(w))$. A direct differentiation gives
\[
 DV_w h=\ip h{Y(w)},\qquad
 D^2V_w[h,k]=-\ip{B_xh}{H_w^{-1}B_xk},\qquad x=\Phi(w).
\]
Indeed, the term containing $\dd f_w$ vanishes by stationarity. The first identity also implies $C^2$ regularity in the relative interior for $r=2$, with continuous second derivatives up to the boundary. Consequently $\sigma>0$ is equivalent to uniform strong concavity of $V$ on the weight simplex. More precisely the largest strong concavity modulus $\kappa$ satisfies
\[
 \sigma^2/L_0\le\kappa\le\sigma^2/\mu .
\]
For the lower bound use $H_w\preceq L_0 I$ in the Hessian identity. For the upper bound use a minimizing pair $(w,h)$ for $\sigma$, with $\norm h=1$, and $H_w\succeq\mu I$. If that pair lies over a proper face, approach $w$ by interior weights as in Theorem~\ref{equiv}. For $r\ge3$, formula~\eqref{second} identifies $-\!D^2V_w$ with $\norm w\,\mathrm{II}_w$.

\section{Perturbing the objectives}\label{stab}
For nonempty compact sets $S,T\subset\M$, let
\[
 d_H(S,T)=\max\{\sup_{x\in S}\inf_{z\in T}d(x,z),
                     \sup_{z\in T}\inf_{x\in S}d(x,z)\}.
\]
Let $\widetilde f_i$ be $C^r$ and uniformly strongly convex, possibly with a different positive modulus. Use tildes for the resulting maps and sets. We only need the gradient error on the original efficient set,
\[
 \delta=\max_{i,x\in P}\norm{\grad\widetilde f_i(x)-\grad f_i(x)}.
\]
\begin{theorem}[Displacement and persistence]\label{stable}
Suppose $\Hess\widetilde f_i\succeq\nu I$ for $\nu>0$. For $\rho>0$ let $\widetilde L_\rho$ bound the norms of the perturbed Hessians on $\{z:d(z,P)\le\rho\}$. Then
\begin{equation}\label{haus}
 d_H(P,\widetilde P)\le \max_{w\in\D}d(\Phi(w),\widetilde\Phi(w))\le\delta/\nu .
\end{equation}
If $\delta/\nu\le\rho$, the perturbed margin satisfies
\begin{equation}\label{margin}
 \widetilde\sigma\ge\sigma-\sqrt m\,\delta(1+\widetilde L_\rho/\nu).
\end{equation}
A positive right-hand side guarantees both embeddings and their face correspondences.
\end{theorem}
\begin{proof}
Fix $w$ and put $x=\Phi(w)$, $z=\widetilde\Phi(w)$. At $x$ the gradient of $\widetilde f_w$ has norm at most $\delta$ by stationarity of $f_w$. Apply \eqref{resid} to $\widetilde f_w$ and pair the two images of each weight to obtain \eqref{haus}. If $d(x,z)\le\rho$, the segment lies in the tube. For $h\in E$ with $\norm h=1$, Lemma~\ref{error} yields
\[
 \norm{\Pi_{z\to x}\widetilde B_z h-B_xh}
 \le\sum_i|h_i|(\widetilde L_\rho d(x,z)+\delta)
 \le\sqrt m\,\delta(1+\widetilde L_\rho/\nu).
\]
Take the minimum over directions and weights. Theorem~\ref{simp} proves the final assertion.
\end{proof}

\begin{corollary}[An explicit sufficient radius]\label{rad}
Let $\widetilde f_i=f_i+\varepsilon u_i$ with $u_i\in C^r$. Assume $\norm{\grad u_i}\le A$ on $P$ and $\norm{\Hess u_i}\le C$ globally. Let $L_\rho$ bound the original Hessian norms on the tube of radius $\rho$. For $\sigma>0$, both embeddings persist if
\begin{equation}\label{thresh}
 |\varepsilon|<
 \min\left\{\frac{\mu\rho}{A+C\rho},
 \frac{\sigma\mu}{\sigma C+\sqrt m\,A(\mu+L_\rho)}\right\}.
\end{equation}
A quotient with zero denominator is interpreted as infinity.
\end{corollary}
\begin{proof}
Write $s=|\varepsilon|$. The first bound gives $\nu=\mu-sC>0$ and $sA/\nu<\rho$. Substitute $\delta\le sA$ and $\widetilde L_\rho\le L_\rho+sC$ into \eqref{margin}. Since $\nu+L_\rho+sC=\mu+L_\rho$, positivity follows from the second bound.
\end{proof}
Along this perturbation the first variation at fixed $w$ is
\[
 \left.\frac{\dd}{\dd\varepsilon}\widetilde\Phi(w)\right|_{\varepsilon=0}
 =-H_w^{-1}\sum_iw_i\grad u_i(\Phi(w)).
\]
This follows by differentiating the same stationarity equation as in Theorem~\ref{simp}. A global bound on the perturbing gradients is unnecessary. For instance, any finite collection of smooth perturbations with compact support satisfies the boundedness assumptions.

\subsection{Estimating the margin from finitely many weights}
The number $\sigma$ depends on all weights. The following estimate separates the error in solving each scalar problem from the error in sampling the simplex.

\begin{proposition}\label{net}
Let $W\subset\D$ be a finite Euclidean $\eta$-net. Suppose $z_v$ satisfies $\norm{\grad f_v(z_v)}\le e$ for each $v\in W$. Let $L$ bound the individual Hessian norms on a geodesically convex ball containing $P$ and the $z_v$. Extend $b$ in \eqref{constants} to all points by the same formula. Then
\[
 \min_{v\in W} b(z_v)-\frac{\sqrt m\,L}{\mu}(K\eta+e)
 \le \sigma \le \min_{v\in W} b(z_v)+\frac{\sqrt m\,L}{\mu}e .
\]
\end{proposition}
\begin{proof}
By parallel transport and Lemma~\ref{error}, $|b(x)-b(z)|\le\sqrt m Ld(x,z)$ on the ball. Select a minimizer $w$ for $b(\Phi(w))$ and a weight $v$ within $\eta$. Equations \eqref{forward} and \eqref{resid} give $d(\Phi(w),z_v)\le(K\eta+e)/\mu$. This gives the lower bound. For the upper bound choose a sample minimizing $b(z_v)$ and compare it with $\Phi(v)$.
\end{proof}
To enclose $P$, choose $o\in\M$ and set $R=\max_i\norm{\grad f_i(o)}/\mu$. Equation \eqref{resid} gives $P\subset\overline B(o,R)$, and the samples lie in $\overline B(o,R+e/\mu)$. On this larger ball one can use $K\le\sqrt m(\mu R+LR)$. A positive lower estimate requires verified bounds on the constants and numerical errors. A positive minimum of sampled singular values by itself is insufficient.

\section{Independent scale changes of positive definite matrices}\label{matrix}
\subsection{The metric and the mean}
Let $\mathbb S_{++}^p$ be the real symmetric positive definite matrices, with symmetric tangent matrices and metric
\[
 g_X(U,V)=\tr(X^{-1}UX^{-1}V),\qquad
 d(X,A)=\norm{\log(X^{-1/2}AX^{-1/2})}_F .
\]
Here $\log$ denotes the symmetric matrix logarithm and $\norm{\cdot}_F$ the Frobenius norm. This space is Hadamard. The complete geodesic through $X,A$ and the logarithm at $X$ are given by \citep{bhatia}
\begin{align*}
 X\#_u A&=X^{1/2}(X^{-1/2}AX^{-1/2})^uX^{1/2},\qquad u\in\R,\\
 \log_X A&=X^{1/2}\log(X^{-1/2}AX^{-1/2})X^{1/2}.
\end{align*}
For $f_i(X)=d(X,A_i)^2/2$ one has $\mu=1$. Thus the unique weighted minimizer solves the Karcher equation \citep{lawson}
\begin{equation}\label{karch}
 \sum_i w_i\log(X^{-1/2}A_iX^{-1/2})=0 .
\end{equation}
Taking traces gives $\log\det\Phi(w)=\sum_iw_i\log\det A_i$.

Write $A_i=e^{s_i}U_i$ with $s_i=p^{-1}\log\det A_i$ and $\det U_i=1$. For $X=e^a Z$ with $\det Z=1$,
\begin{equation}\label{product}
 d(X,A_i)^2=p(a-s_i)^2+d(Z,U_i)^2.
\end{equation}
Indeed, the normalized logarithm in the distance formula is $(s_i-a)I+\log(Z^{-1/2}U_iZ^{-1/2})$, an orthogonal sum because the second term has trace zero. The determinant-one matrices form a totally geodesic submanifold by the geodesic formula. Let $\Psi(w)$ denote the weighted mean of the $U_i$. It has determinant one. For perturbed centres $\widehat A_i=e^{t_i}A_i$, \eqref{product} yields
\begin{equation}\label{scale}
 \Phi(w)=e^{w^\top s}\Psi(w),\quad
 \widehat\Phi(w)=e^{w^\top(s+t)}\Psi(w),\quad
 d(\Phi(w),\widehat\Phi(w))=\sqrt p\,|w^\top t|.
\end{equation}

\begin{proposition}[Hausdorff displacement]\label{matrixhaus}
One has $d_H(P,\widehat P)\le\sqrt p\,\norm{t}_\infty$. Equality holds if some $j$ with $|t_j|=\norm{t}_\infty$ has either $s_j=\max_i s_i$ and $t_j\ge0$, or $s_j=\min_i s_i$ and $t_j\le0$.
\end{proposition}
\begin{proof}
The upper bound follows from \eqref{scale}. The function $X\mapsto\log\det X/\sqrt p$ is $1$-Lipschitz by \eqref{product}. Its image on $P$ is $\sqrt p[\min_i s_i,\max_i s_i]$. In either case the value at $\widehat A_j\in\widehat P$ is at distance $\sqrt p\,|t_j|$ from that interval.
\end{proof}
The bound can be strict. For $A_1=I,A_2=eI$ the perturbation $t=(1,-1)$ swaps the two centres. The efficient segment is unchanged although the maximal displacement at fixed weight is $\sqrt p$.

\subsection{An exact radius for loss of differential rank}
Define
\[
 r_*=\inf\{\norm t_\infty:\exists w\in\D,\ \ker D\widehat\Phi_w|_E\ne\{0\}\},
 \qquad \inf\varnothing=+\infty .
\]
For each weight, put $Z=\Psi(w)$ and
\[
 \mathcal K_w=\left\{h\in E:\sum_i h_i\log(Z^{-1/2}U_i Z^{-1/2})=0\right\}.
\]
Only the normalized centres enter these subspaces. In particular, changing the scales does not require recomputing them.
\begin{theorem}[Scale radius for any number of centres]\label{exact}
With the preceding notation,
\begin{equation}\label{radius}
 r_*=\inf_{\substack{w\in\D,\ h\in\mathcal K_w\\\norm h_1=1}} |h^\top s| .
\end{equation}
Whenever the constraint set is nonempty the infimum is attained. If any $\mathcal K_w$ has dimension at least two, $r_*=0$. If all these spaces are trivial, $r_*=+\infty$.
\end{theorem}
\begin{proof}
By \eqref{jac}, loss of rank at $w$ means that some nonzero $h\in E$ annihilates the combination of the perturbed gradients. Congruence by $\widehat\Phi(w)^{-1/2}$ converts this equation into a sum of matrix logarithms. As in \eqref{product}, its trace-free part vanishes precisely for $h\in\mathcal K_w$. Its scalar part vanishes precisely when $h^\top(s+t)=0$, since $\one^\top h=0$.

For fixed $h$ with $\norm h_1=1$, H\"older's inequality gives $\norm t_\infty\ge |h^\top s|$. Equality is realized by $t_i=-(h^\top s)\operatorname{sgn}(h_i)$, taking $\operatorname{sgn}(0)=0$. This proves \eqref{radius}. Continuity of $\Psi$ and of the matrix operations makes the feasible set closed in the product of the compact simplex and the unit $\ell^1$ sphere. Finally, a linear functional on a space of dimension at least two has a nonzero kernel vector. Apply this observation to $h\mapsto h^\top s$ on $\mathcal K_w$.
\end{proof}

\subsection{Rank loss and failure of identification}
A rank defect at a boundary point need not provide a feasible competing weight. To make this distinction precise, define
\[
 r_{\rm id}=\inf\{\norm t_\infty:\widehat\Phi(u)=\widehat\Phi(v)
             \text{ for some } u,v\in\D,\ u\ne v\}.
\]
\begin{proposition}\label{ambiguity}
With $C_w$ the feasible cone defined in Section~\ref{pre},
\[
 r_{\rm id}=\inf_{\substack{w\in\D,\ h\in\mathcal K_w\cap C_w\\\norm h_1=1}}
 |h^\top s|\ \ge r_* .
\]
If a minimizing pair in \eqref{radius} has $w$ in the relative interior of $\D$, equality holds and a scale change of size $r_*$ makes two distinct weights indistinguishable.
\end{proposition}
\begin{proof}
For fixed $t$ and $w$, Proposition~\ref{boundary} requires a nonzero kernel direction in $C_w$. The trace decomposition used in Theorem~\ref{exact} reduces this condition to $h\in\mathcal K_w\cap C_w$ and $h^\top(s+t)=0$. Normalizing by $\norm h_1$ preserves the cone. The same sign choice as before minimizes the norm of $t$. At an interior point $C_w=E$, proving the final assertion.
\end{proof}
No general attainment claim for $r_{\rm id}$ follows from compactness of the simplex alone. The condition $h\in C_w$ can fail in a limit where a positive weight tends to zero.

\subsection{The three-centre formula}

\begin{corollary}[Three centres]\label{three}
Suppose $m=3$. If the $U_i$ do not lie on a common geodesic, then $r_*=+\infty$. If all $U_i$ coincide, then $r_*=0$. In the remaining case, write $U_i=\gamma(q_i)$ on a common nonconstant affine-parametrized geodesic. Put
\[
 c=(q_2-q_3,q_3-q_1,q_1-q_2)^\top .
\]
Then
\begin{equation}\label{threeeq}
 r_*=\frac{|c^\top s|}{\norm c_1}.
\end{equation}
\end{corollary}
\begin{proof}
If $\mathcal K_w$ is nontrivial, the gradient map for the normalized centres has rank at most one, since it kills both $w$ and a nonzero element of $E$. Hence the three vectors $\log_Z U_i$ lie on the same line in $T_Z\M$, or all vanish. Exponentiating gives collinearity or coincidence. If all centres coincide, $\mathcal K_w=E$ has dimension two. Otherwise, in the collinear case, $\Psi(w)=\gamma(w^\top q)$ by stationarity along the geodesic, since the three logarithms are multiples of its velocity with coefficients $q_i-w^\top q$. Thus $\mathcal K_w=E\cap q^\perp=\R c$ independently of $w$. Theorem~\ref{exact} gives \eqref{threeeq}.
\end{proof}
For three centres, $r_{\rm id}=r_*$ since the normalized kernel in the collinear case is independent of the weight and one can choose an interior weight. The quotient in \eqref{threeeq} is unchanged by an affine reparametrization of the geodesic. In particular, an infinite radius refers only to scalar rescaling. Moving the determinant-one components can still cause degeneracy.

\section{Three centres under unrestricted perturbations}\label{unrestricted}
Scale perturbations preserve the normalized matrices. We now allow each centre to move independently in a Hadamard manifold $\M$ of dimension at least two. Denote the original triple by $A=(A_1,A_2,A_3)$ and keep the objectives $d(x,A_i)^2/2$. Define
\[
 R(A)=\inf_B\left\{\max_{1\le i\le3}d(A_i,B_i):
   \text{the weight map for }B\text{ fails to be immersive}\right\}.
\]
In contrast to $r_*$, the units of $R(A)$ are distances in the decision space.

\begin{lemma}\label{line}
For a triple of centres the following are equivalent: loss of differential rank at some weight, containment of all centres in one complete geodesic, and existence of distinct weights producing the same decision.
\end{lemma}
\begin{proof}
If rank is lost, the three logarithms at the corresponding mean span a space of dimension at most one. Exponentiating this space proves collinearity, including the case of coincidence. On a common unit-speed geodesic $\gamma$, write $B_i=\gamma(q_i)$. The weighted mean is $\gamma(w^\top q)$ by the first-order condition. Since $\dim E=2$, some nonzero $h\in E$ satisfies $q^\top h=0$. An interior weight and a short displacement along $h$ give the same mean. Finally, nonuniqueness implies loss of rank by Theorem~\ref{simp}.
\end{proof}

Let $[A_i,A_k]$ denote the minimizing segment and put
\[
 h(A)=\min_{\{i,j,k\}=\{1,2,3\}}d(A_j,[A_i,A_k]).
\]
We use segments in this definition so that the distance is unambiguous for an obtuse triangle or repeated vertices.

\begin{theorem}[Distance to geodesic alignment]\label{tube}
Let $\mathcal L$ be the set of complete geodesic lines in $\M$. Then
\begin{equation}\label{half}
 R(A)=\min_{\ell\in\mathcal L}\max_i d(A_i,\ell),
 \qquad \tfrac12 h(A)\le R(A)\le h(A).
\end{equation}
If the three points lie in an isometrically embedded totally geodesic Euclidean plane, $R(A)=h(A)/2$, even when the perturbed points may leave the plane.
\end{theorem}
\begin{proof}
By Lemma~\ref{line} every admissible $B$ is a collinear triple. Conversely, on a fixed line the best points can be chosen separately by projection. These projections exist since a complete geodesic is closed and the manifold is proper. To see attainment, take a minimizing sequence of triples. The three components lie in fixed compact balls. Collinearity is closed: after passing to a subsequence with the same middle index $j$, the equality
$d(B_i,B_k)=d(B_i,B_j)+d(B_j,B_k)$ passes to the limit. Uniqueness of geodesics implies collinearity of the limit. A complete line through it exists by geodesic completeness.

For any such triple write $B_j$ as the point at parameter $u\in[0,1]$ on the segment from $B_i$ to $B_k$. Let $A(u)$ be the corresponding point on $[A_i,A_k]$. Convexity of distance between geodesics gives
\[
 d(A(u),B_j)\le (1-u)d(A_i,B_i)+u d(A_k,B_k).
\]
This inequality follows from the nonpositive-curvature comparison inequality for segments with a common endpoint, applied twice with an intermediate segment from $A_i$ to $B_k$. Adding $d(A_j,B_j)$ bounds $h(A)$ by twice the largest displacement. For the upper bound, move only the point minimizing the distance to the opposite segment onto that segment.

In a flat, a noncollinear triangle has a longest side of length $b$. The perpendicular from the opposite vertex meets this side, since the angles at its endpoints are acute. The corresponding altitude is $2\,\mathrm{area}/b$. Every other vertex-to-segment distance is at least the altitude to its supporting line, which is at least $2\,\mathrm{area}/b$. Thus the smallest distance is $h(A)$. The line halfway between the longest side and its parallel through the opposite vertex has all three distances $h(A)/2$. The ambient lower bound establishes optimality. Collinear triples have radius zero.
\end{proof}

For three positive definite matrices, a pure scale change has $d(A_i,e^{t_i}A_i)=\sqrt p\,|t_i|$. Thus $R(A)\le\sqrt p\,r_*$, and the two radii can differ substantially. In particular $R(A)$ is always finite, even for the example in Section~\ref{noncomm} with $r_*=\infty$.

\subsection{A finite calculation in the hyperbolic plane}\label{hyper}
The radius in \eqref{half} uses the maximum of the distances to a single line. This definition matters in hyperbolic geometry. For example, \citet{lassak} studies a width defined using supporting ultraparallel hyperplanes. The calculation below uses a symmetric tube about a geodesic, whose boundary curves need not themselves be geodesics.

Use the hyperboloid model of curvature $-1$ with Lorentz product
$[x,y]=-x_0y_0+x_1y_1+x_2y_2$. Points satisfy $[x,x]=-1$, $x_0>0$, and $\cosh d(x,y)=-[x,y]$. A complete line has the form $\ell_n=\{x:[x,n]=0\}$ for a unit spacelike vector $n$, that is, $[n,n]=1$. These facts follow from the geodesic formula $\gamma(t)=\cosh(t)x+\sinh(t)v$ for a unit tangent vector $v$ at $x$.

\begin{proposition}[Radius from three pairwise distances]\label{lorentz}
Let $A_1,A_2,A_3$ be noncollinear in $\mathbb H^2$ and define the matrix $D$ by $D_{ij}=-\cosh d(A_i,A_j)$. Then
\begin{equation}\label{signs}
 R(A)=\operatorname{arsinh}\left(
     \left[\max_{\epsilon\in\{-1,1\}^3}\epsilon^\top D^{-1}\epsilon\right]^{-1/2}\right).
\end{equation}
Simultaneous reversal of the signs leaves the expression unchanged, so only four quadratic forms need to be evaluated.
\end{proposition}
\begin{proof}
For a point $x$ put $b=[x,n]$. The vector $z=(x-bn)/\sqrt{1+b^2}$ belongs to $\ell_n$: its squared Lorentz norm is $-1$ and $[x,z]<0$ selects the same time orientation. For $y\in\ell_n$, $-[x,y]=-\sqrt{1+b^2}[z,y]\ge\sqrt{1+b^2}$, with equality at $z$. Hence $\sinh d(x,\ell_n)=|b|$.

Noncollinearity implies that the three $A_i$ form a linear basis. Indeed the span of two distinct points intersects the hyperboloid in their line. Thus their Lorentz Gram matrix $D$ is invertible. For $b_i=[A_i,n]$ the coefficients of $n$ in this basis are $D^{-1}b$, so $[n,n]=b^\top D^{-1}b$. By Theorem~\ref{tube}, $\sinh R(A)$ is the minimum of $\norm b_\infty$ subject to $b^\top D^{-1}b=1$.

Set $M=\max_{\norm z_\infty\le1} z^\top D^{-1}z$. It is positive because spacelike vectors exist. Scaling a feasible $b$ into the cube and rescaling a maximizer back to the level set show that the minimum is $M^{-1/2}$. Although the quadratic form is indefinite, each diagonal entry of $D^{-1}$ is positive. Indeed the vector dual to $A_i$ is orthogonal to the two other points and hence spacelike, with squared norm $(D^{-1})_{ii}$. The objective is therefore convex in each coordinate separately. Replacing one coordinate at a time by a maximizing endpoint yields a vertex with value $M$, proving \eqref{signs}.
\end{proof}

\begin{example}[Strictness of the lower bound]\label{equilateral}
For an equilateral triangle of side length $\operatorname{arcosh}2$,
$D=I-2\one\one^\top$ and $D^{-1}=I-\tfrac25\one\one^\top$. The maximum in \eqref{signs} is $3-2/5=13/5$ since the smallest absolute sum of three signs is one. The perpendicular from a vertex meets the midpoint of the opposite side by reflection symmetry. The midpoint is $(A_1+A_2)/\sqrt6$, whose negative Lorentz product with $A_3$ is $4/\sqrt6$. Thus $\sinh h(A)=\sqrt{5/3}$ and
\[
 \tfrac12 h(A)=\tfrac12\operatorname{arsinh}\sqrt{5/3}
 \simeq0.53647
 \quad<\quad R(A)=\operatorname{arsinh}\sqrt{5/13}\simeq0.58605 .
\]
The flat formula therefore cannot be used unchanged on a general Hadamard manifold.
\end{example}

\section{Numerical examples}\label{num}
\subsection{A noncommuting triple with no loss of rank under scaling}\label{noncomm}
Consider three synthetic covariance matrices
\[
 A_1=\diag(2,1/2),\qquad A_2=\diag(1/2,2),\qquad
 A_3=\begin{pmatrix}2&1\\1&2\end{pmatrix}.
\]
The first two matrices attach opposite relative importance to the two coordinates. The third introduces positive covariance. In particular $A_1A_3\ne A_3A_1$. The full geodesic through $U_1=A_1$ and $U_2=A_2$ is diagonal, whereas $U_3=A_3/\sqrt3$ has a nonzero off-diagonal entry. Corollary~\ref{three} gives $r_*=\infty$. We increase only the scale of $A_3$, using $t=(0,0,0.03)^\top$. Since $\det A_3=3$ is maximal, Proposition~\ref{matrixhaus} gives
\[
 d_H(P,\widehat P)=0.03\sqrt2\simeq0.0424264 .
\]
At weights $w=(1/2,1/2,0)$, the midpoint of the first two centres is $I$ and does not move. At equal weights, the determinant is $3^{1/3}$ and the displacement is $0.01\sqrt2$. The largest movement occurs at the third vertex.

\paragraph{Computation.}
We use the $325$ triples $(i,j,24-i-j)/24$ with $i,j\ge0$ integers and $i+j\le24$. For each of the two data sets and each weight, start at $X=I$. Let $D$ be the left side of \eqref{karch}. Stop if $\norm D_F<10^{-12}$, and otherwise set
\[
 X\ \leftarrow\ X^{1/2}\exp(0.8D)X^{1/2}.
\]
The step size is specific to this experiment. We do not assume convergence for arbitrary data. The affine-invariant gradient norm is $\norm D_F$, so \eqref{resid} bounds distance to the exact mean in exact arithmetic. All 650 solves met the stopping test within the limit of 200 iterations. The largest observed residual was $9.85\times10^{-13}$ and the largest absolute discrepancy from $\sqrt2\,|w^\top t|$ was $4.87\times10^{-14}$ or less. These floating-point checks are distinct from the proof of the global Hausdorff formula.

\begin{figure}[H]\centering
\includegraphics[width=.96\linewidth]{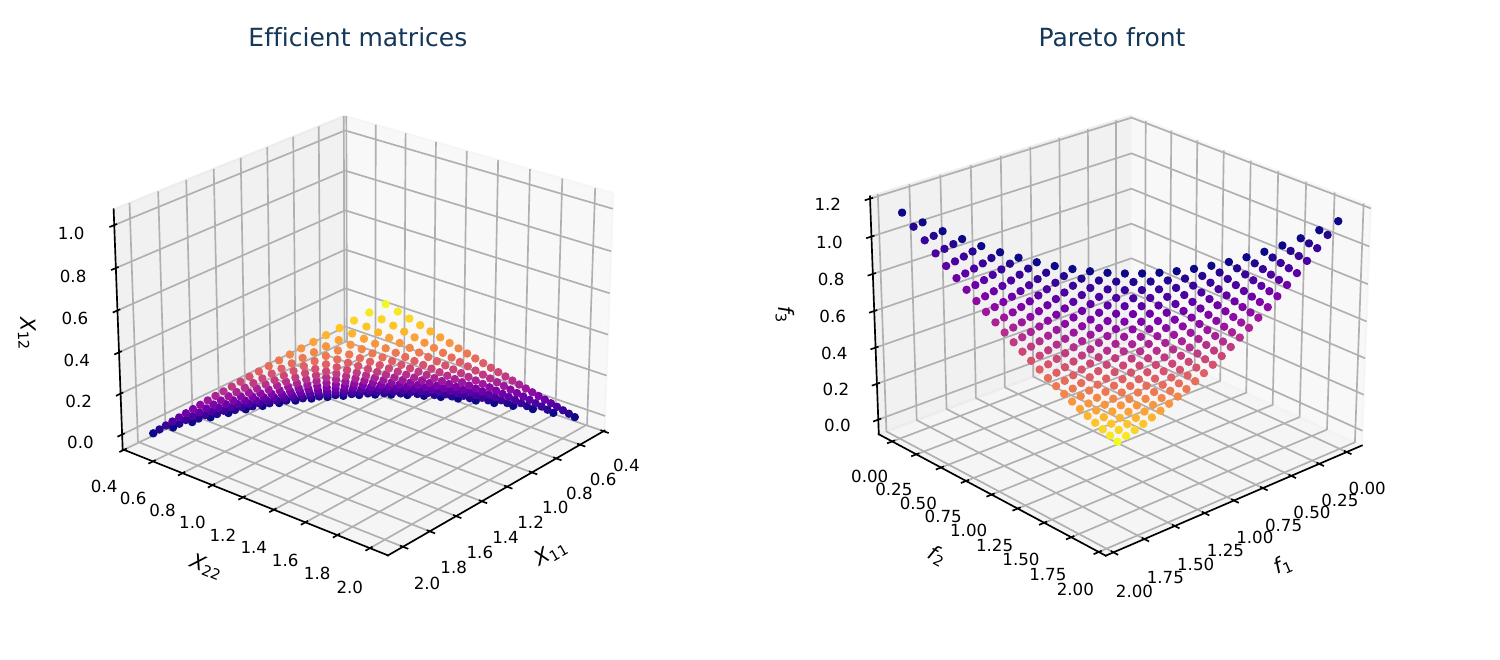}
\caption{Efficient matrices in entry coordinates (left) and their objective vectors (right). Each point represents one weight on the grid. Purple corresponds to $w_3=0$ and yellow to $w_3=1$. Euclidean distances in the left panel do not represent affine-invariant distances.}\label{fig}
\end{figure}

\begin{table}[H]\centering
\caption{Selected weights, original objective values and displacement of the decision. The last column compares solutions at identical weights.}\label{tab}
\begin{tabular}{@{}lrrrr@{}}\toprule
$w$&$f_1$&$f_2$&$f_3$&$d(\Phi(w),\widehat\Phi(w))$\\\midrule
$(1,0,0)$&0.000000&1.921812&1.129754&0.000000\\
$(0,0,1)$&1.129754&1.129754&0.000000&0.042426\\
$(1,1,0)/2$&0.480453&0.480453&0.603474&0.000000\\
$(1,0,1)/2$&0.282438&1.195358&0.282438&0.021213\\
$(1,1,1)/3$&0.545802&0.545802&0.281035&0.014142\\\bottomrule
\end{tabular}
\end{table}
At equal weights the computed matrix is
$\left(\begin{smallmatrix}1.217520&0.200263\\0.200263&1.217520\end{smallmatrix}\right)$.
The equality of the first two objective values in Table~\ref{tab} follows from symmetry under coordinate exchange and uniqueness of the mean. Figure~\ref{fig} shows how the same weights generate two distinct surfaces.

\subsection{A finite radius and an explicit loss of identifiability}
Let $\gamma(q)=\diag(e^q,e^{-q})$, $q=(-1,0,1)^\top$ and $s=(0,0.4,0)^\top$. Take $A_i=e^{s_i}\gamma(q_i)$. Here $c=(-1,2,-1)^\top$, so \eqref{threeeq} gives $r_*=0.8/4=0.2$. The perturbation $t=(a,-a,a)^\top$ reaches this bound when $a=0.2$. All three log-scales are then $0.2$. The weight $(0,1,0)$ and the weight $(1/2,0,1/2)$ now give the same matrix $e^{0.2}I$.

\begin{figure}[htbp]\centering
\includegraphics[width=\linewidth]{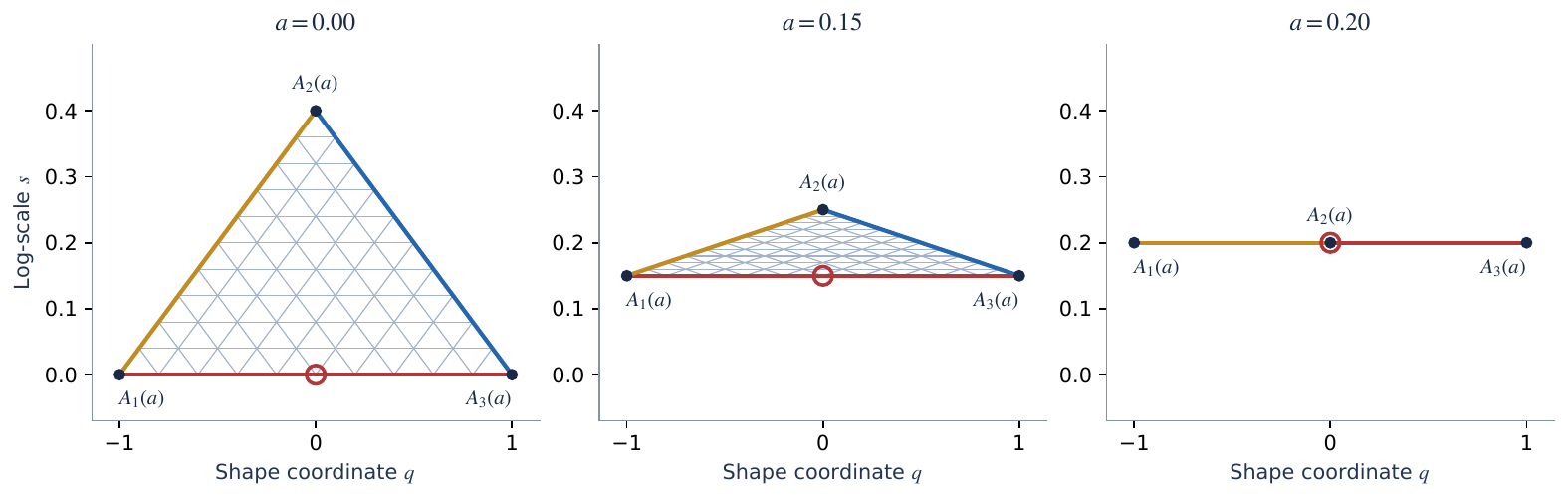}
\caption{The efficient triangle in shape and log-scale coordinates for $t=(a,-a,a)$. Each panel uses the same axis limits. The red circle is the midpoint of the two outer centres. The second centre coincides with this midpoint at $a=0.2$. The grid shows the images of constant-weight lines.}\label{coll}
\end{figure}

This example also checks the singular-value calculation without solving a nonlinear equation. In logarithmic diagonal coordinates the metric is Euclidean. The two rows of the centre matrix are $(s+t+q)^\top$ and $(s+t-q)^\top$. On $E$ the gradient combination is the negative of this matrix, since the common decision term cancels. In the orthonormal directions $q/\sqrt2$ and $c/\sqrt6$ the images are orthogonal with lengths $2$ and $2|0.4-2a|/\sqrt3$, respectively. Consequently, for $0\le a\le0.2$,
\[
 \sigma(a)=2(0.4-2a)/\sqrt3 .
\]
For $a=0,0.1,0.19,0.2$ a direct singular value decomposition gives $0.461880$, $0.230940$, $0.023094$ and less than $10^{-15}$, respectively. Figure~\ref{coll} illustrates the loss of injectivity. The radius is an optimization over all scale changes. The path above attains it, while the lower bound against every other path follows from Theorem~\ref{exact}.

\paragraph{How conservative is the general estimate?}
All centres in this example remain diagonal. In log-diagonal coordinates each objective is half the squared Euclidean distance to a point in $\R^2$. The full mean is diagonal by \eqref{karch}, so working in this plane gives the same decision map and differential rank. Here $\nu=\widetilde L_\rho=1$ and $\delta=\sqrt2\norm t_\infty$ for arbitrary scale changes. Taking $\rho$ large enough, \eqref{margin} guarantees regularity for
\[
 \norm t_\infty < \frac{\sigma(0)}{2\sqrt6}
 =\frac{0.4}{3\sqrt2}\simeq 0.09428 .
\]
The exact threshold $0.2$ is more than twice as large. The estimate compares two gradients at different decisions separately. In the flat coordinates the common decision term cancels on $E$, which explains part of the loss.

\begin{figure}[htbp]\centering
\includegraphics[width=.96\linewidth]{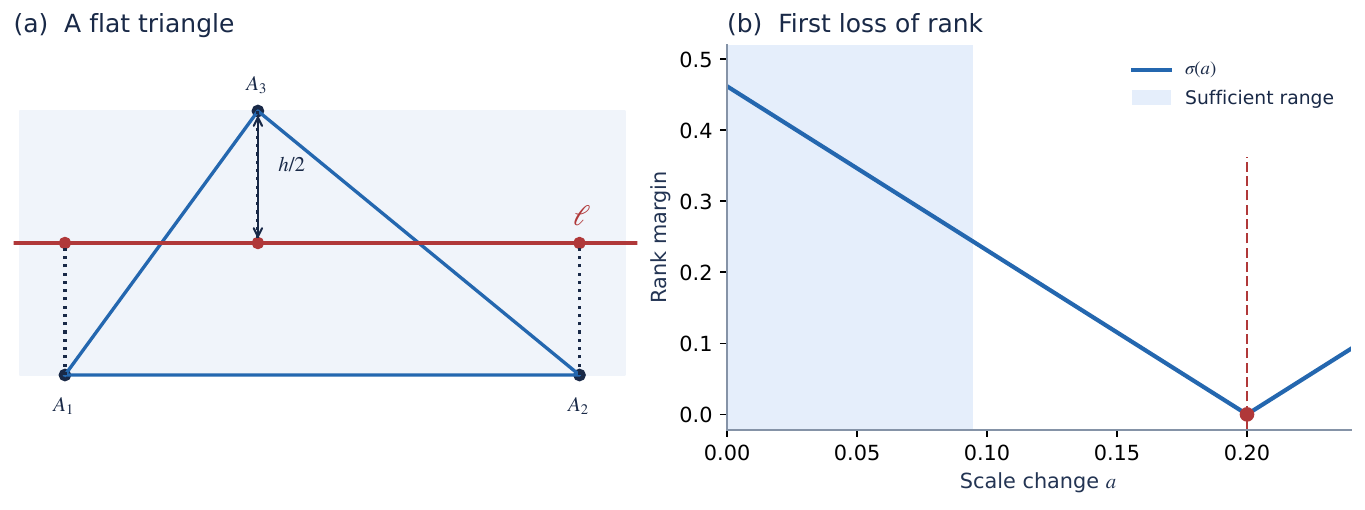}
\caption{Left, the construction in the proof of Theorem~\ref{tube} for a generic flat triangle. Red points are projections onto the middle line. Right, the singular value margin for the diagonal example. The shaded region is certified by the general perturbation bound. The margin vanishes at $0.2$ and becomes positive again afterwards.}\label{width}
\end{figure}

\paragraph{Comparison with unrestricted perturbations.}
In the diagonal flat the mapping $(q,s)\mapsto (s+q,s-q)$ multiplies Euclidean distances by $\sqrt2$. The segment between the two outer centres is the longest side. Its altitude is $0.4\sqrt2$, so Theorem~\ref{tube} gives $R(A)=0.2\sqrt2$. Here the minimizing displacement is achieved by pure changes of scale. Figure~\ref{width} illustrates the geometry of this equality and the distinction between a guaranteed bound and a sharp threshold.
\section{Conclusion}
The gradient map restricted to weight differences has two roles. Its smallest singular value controls recovery of preferences from the observed decision, and its variation bounds the range of perturbations for which the parametrization remains regular. For positive definite matrices, the scalar component of the logarithms can reduce the dimension of the normalized gradient kernel on $E$ by at most one. This explains the obstruction from a kernel of dimension two in Theorem~\ref{exact} and reduces the three-centre case to a scalar calculation.

Two limitations remain. For more than three centres, \eqref{radius} still requires a search over normalized means and null directions. For unrestricted changes of three centres, Theorem~\ref{tube} gives a geometric minimization problem. Proposition~\ref{lorentz} reduces this search to four evaluations in the hyperbolic plane. An analogous finite procedure on a general variable-curvature manifold is still missing from this analysis.

\section*{Declaration of AI Assistance}

During the preparation of this manuscript, the author engaged in discussions  with ChatGPT to explore mathematical ideas, improve the clarity of the exposition,  and obtain assistance with language editing, LaTeX formatting, and numerical  computations. The author assumes full responsibility for the mathematical content, the validity of the results and proofs, and the final version of the manuscript.

\small\setlength{\bibsep}{2pt}

\end{document}